\documentclass[a4paper,reqno]{amsart}

\usepackage{amssymb}
\usepackage{mathtools}
\usepackage{a4wide,amsmath}
\usepackage{mathrsfs}
\usepackage{amsthm}
\usepackage{enumerate}
\usepackage[T1]{fontenc}
\usepackage[utf8]{inputenc}
\usepackage{lmodern}
\usepackage{hyperref}

\hypersetup{hidelinks}
\numberwithin{equation}{section}
\numberwithin{figure}{section}
\numberwithin{table}{section}
\long\def\MSC#1\EndMSC{\def\arg{#1}\ifx\arg\empty\relax\else
	{\narrower\noindent%
		{2020 Mathematics Subject Classification}: #1\par} \fi}
\long\def\KEY#1\EndKEY{\def\arg{#1}\ifx\arg\empty\relax\else
	{\narrower\noindent%
		Keywords: #1\par} \fi}

\theoremstyle{plain}
\newtheorem{theorem}{Theorem}[section]
\newtheorem{lemma}[theorem]{Lemma}

\theoremstyle{definition}

\newtheorem{lorentzdef}{Definition}[section]

\theoremstyle{remark}

\newtheorem*{remark*}{Remark}

\newcommand{\norm}[1]{\lVert#1\rVert}

\newcommand{\inner}[1]{\langle#1\rangle}
\newcommand{\I}{\mathrm{i}}
\newcommand{\e}{\mathrm{e}}
\newcommand{\di}{\mathrm{d}}
\newcommand{\R}{\mathbb{R}}
\newcommand{\C}{\mathbb{C}}
\newcommand{\T}{\mathcal{T}}
\newcommand{\dx}{\,\di x}
\newcommand{\dy}{\,\di y}
\newcommand{\dt}{\,\di t}
\newcommand{\ds}{\,\di s}

\newcommand{\test}{C_c^\infty(\R^3\setminus\{0\})}
\hypersetup{pdftitle={Weighted dispersive decay for the energy-critical nonlinear
Schr\"odinger equation with an attractive inverse-square potential},
pdfauthor={Tiesong Jiang and Kexue Li}}

\begin{document}

\title[Weighted dispersive decay for the energy-critical NLS]
{Weighted dispersive decay for the energy-critical nonlinear
Schr\"odinger equation with an attractive inverse-square potential}

\author[T.~Jiang]{Tiesong Jiang}
\address[T.~Jiang]{School of Mathematics, Xi'an Jiaotong University, Xi'an 710049, China.}
\email{\href{mailto:1162163756jts@stu.xjtu.edu.cn}{1162163756jts@stu.xjtu.edu.cn}}

\author[K.~Li]{Kexue Li}
\address[K.~Li]{School of Mathematics, Xi'an Jiaotong University, Xi'an 710049, China.}
\email{\href{mailto:kxli@mail.xjtu.edu.cn}{kxli@mail.xjtu.edu.cn}\enspace{\normalfont\emph{(corresponding author)}}}

\begin{abstract}
We prove weighted dispersive estimates for the three-dimensional defocusing
quintic Schr\"odinger equation with inverse-square potential $a|x|^{-2}$,
where $-\frac14+\frac1{25}<a<0$. We also determine the sharp spatial
weight exponents in the nonlinear endpoint and homogeneous conjugation
estimates.
\end{abstract}

\maketitle

\KEY
Energy-critical nonlinear Schr\"odinger equation, inverse-square potential,
\mbox{weighted} dispersive estimates, Lorentz spaces.
\EndKEY

\MSC
35Q55, 35B40, 35P25, 42B37.
\EndMSC

\tableofcontents

\section{Introduction}

We consider the defocusing energy-critical Schr\"odinger equation
\begin{equation}\label{eq:nls}
 \begin{cases}
 \I\partial_t u=Hu+F(u), & (t,x)\in\R\times\R^3,\\
 u(0,x)=f(x), & x\in\R^3,
 \end{cases}
 \qquad H=-\Delta+\dfrac{a}{|x|^2},\qquad F(u)=|u|^4u.
\end{equation}
We take $H$ with initial domain $\test$ and use its Friedrichs extension
in $L^2(\R^3)$~\cite[Section~1.1]{Sobolev}.
The parameters $a$ and $\sigma$ are fixed throughout and satisfy
\begin{equation}\label{eq:range}
 -\frac14+\frac1{25}<a<0,\qquad
 \sigma=\frac12-\sqrt{\frac14+a}\in(0,3/10).
\end{equation}
We identify $\dot H^1(\R^3)$ with
$\{f\in L^6(\R^3):\nabla f\in L^2(\R^3)\}$ and set $E=\norm{\nabla f}_2$.
The constants $C_a(E)$ and $C_{a,p}(E)$ may vary from line to line and
are nondecreasing and locally bounded in $E$.

Killip, Miao, Vi\c{s}an, Zhang and Zheng~\cite[Theorem~1.2]{KMVZZ}
proved that for every $f\in\dot H^1(\R^3)$, \eqref{eq:nls} admits a
unique global strong solution $u\in C(\R;\dot H^1(\R^3))\cap
L^{10}(\R\times\R^3)$. Writing $U(t)=\e^{-\I tH}$ and $S_t f=u(t)$,
we have
\begin{equation}\label{eq:duhamel}
 u(t)=U(t)f-\I\int_0^t U(t-s)F(u(s))\ds.
\end{equation}
\begin{samepage}
Lemma~\ref{lem:radial} gives a radial $f\in\test$ such that
$|x|^\sigma U(1)f(x)\to c\ne0$ as $x\to0$. Hence the unweighted
$L^{p'}\to L^p$ dispersive estimate for $U(t)$ fails for $p\geq3/\sigma$.
Our first result extends the weighted dispersive estimate of Fanelli,
Felli, Fontelos and Primo~\cite[(1.29)]{FFFP} to the nonlinear
flow, including the endpoint $p=\infty$.
\par\end{samepage}

\subsection{Main results}
Let $2\leq p\leq\infty$, $1/p+1/p'=1$ and $\theta=1-2/p$.
For $t\ne0$, set
\[
 w(x)=1+|x|^{-\sigma},\qquad W_t(x)=1+|t|^{\sigma/2}|x|^{-\sigma}.
\]

\begin{theorem}[Weighted dispersive decay]\label{thm:decay}
Let $f\in\dot H^1(\R^3)\cap L^{p'}(\R^3)$. For every $t\ne0$,
\begin{equation}\label{eq:fixed}
 \norm{w^{-\theta}S_t f}_p
 \leq C_{a,p}(E)
 \left(\frac{1+|t|^\sigma}{|t|^{3/2}}\right)^\theta
 \norm{w^\theta f}_{p'}.
\end{equation}
More precisely,
\begin{equation}\label{eq:scaled}
 \norm{W_t^{-\theta}S_t f}_p
 \leq C_{a,p}(E)|t|^{-3\theta/2}\norm{W_t^\theta f}_{p'}.
\end{equation}
\end{theorem}

Let $B_1$ denote the unit ball. By~\eqref{eq:range},
$w^\theta,W_t^\theta\in L^3(B_1)$ for each $t\ne0$.
Since $f\in L^6$, H\"older's inequality gives
$w^\theta f,W_t^\theta f\in L^2(B_1)\subset L^{p'}(B_1)$.
Both weights are bounded on $B_1^c$, so the right-hand sides of
\eqref{eq:fixed} and~\eqref{eq:scaled} are finite.

Since $W_{\lambda^2t}(\lambda x)=W_t(x)$, \eqref{eq:scaled} respects
the scaling $u(t,x)\mapsto\lambda^{1/2}u(\lambda^2t,\lambda x)$
of~\eqref{eq:nls}.
At $p=\infty$, we separate the contributions of $f$ and $|x|^{-\sigma}f$.

\begin{theorem}\label{thm:refined}
Let $f\in\dot H^1(\R^3)$ and set $A=\norm{f}_1$ and $B=\norm{|x|^{-\sigma}f}_1$.
If $A+B<\infty$, then for every $t\ne0$ and almost every $x\in\R^3$,
\begin{equation}\label{eq:pointwise}
 |S_t f(x)|\leq C_a(E)|t|^{-3/2}
 \bigl[A+\bigl(|t|^{\sigma/2} A+|t|^\sigma B\bigr)|x|^{-\sigma}\bigr].
\end{equation}
Each of the following estimates holds whenever its right-hand side is finite.
\begin{gather}
 \iint_{\R\times\R^3}|u(t,x)|^5\dx\dt\leq C_a(E)A,\label{eq:unw}\\
 \iint_{\R\times\R^3}|x|^{-\sigma}|u(t,x)|^5\dx\dt\leq C_a(E)B.\label{eq:pure}
\end{gather}
In particular, \eqref{eq:pure} does not require $f\in L^2$.
\end{theorem}

For $\alpha\in\R$, set $w_\alpha(x)=1+|x|^{-\alpha}$.

\begin{theorem}\label{thm:powers}
Assume~\eqref{eq:range}.
\begin{enumerate}[\rm (i)]
\item Let $\alpha\geq0$. The estimate
\begin{equation}\label{eq:alphaN}
 \norm{w_\alpha^{-1}S_t f}_\infty
 \leq C_{a,\alpha}(E)\frac{1+|t|^\sigma}{|t|^{3/2}}\norm{w_\alpha f}_1
\end{equation}
holds with $C_{a,\alpha}(E)$ locally bounded in $E$ for all $t\ne0$
and all $f\in\dot H^1(\R^3)$ satisfying $w_\alpha f\in L^1$
if and only if $\alpha\geq\sigma$.
\item Let $\alpha\in\R$. The estimate
\begin{equation}\label{eq:alphaL}
 \norm{|x|^{\alpha}U(\tau)(|x|^{-\alpha} G)}_\infty
 \leq C_{a,\alpha}|\tau|^{-3/4}\norm{\nabla G}_{6/5}
\end{equation}
holds for all $G\in\test$ and all $\tau\ne0$ if and only if
$\sigma\leq\alpha\leq3/4$.
\end{enumerate}
\end{theorem}

\subsection{Relation to earlier results}
Fanelli, Felli, Fontelos and Primo~\cite{FFFP,Frequency} established
weighted dispersive estimates for $U(t)$ and analyzed the contribution
of the lowest spherical modes. For $2\leq p<3/\sigma$, Miao, Su and
Zheng~\cite{MSZ} proved the unweighted $L^{p'}\to L^p$
estimate with decay $|t|^{-3(1/2-1/p)}$.

For the free NLS, Fan, Killip, Vi\c{s}an and Zhao~\cite{FKVZ} and
Kowalski~\cite{Kowalski} proved dispersive estimates in the mass-critical
and energy-critical cases, respectively. We adapt their Lorentz space
estimates and time partitions.
For $a\geq0$, Wang, Xu and Zhang~\cite[Theorem~1.2]{WXZ} proved
dispersive decay for $2<p<\infty$. Jiang and Li~\cite[Theorem~1.2]{JL}
obtained the $L^1\to L^\infty$ estimate for $a\geq0$ and, under~\eqref{eq:range},
unweighted decay for $2<p<p_*:=3/\sigma$ with the endpoint bound
$L^{p_*',1}\to L^{p_*,\infty}$. The weights in Theorem~\ref{thm:decay}
yield strong-type estimates even for $p_*\leq p\leq\infty$.

\subsection{Outline of the proof}
For $p=\infty$, fix $T>0$ and set $W=W_T$ and $\di\mu=W^2\dx$.
The $L^1(\mu)\to L^\infty$ bound for $\T_\tau=W^{-1}U(\tau)W$
has a nonintegrable singularity of order $|\tau|^{-3/2}$ at $\tau=0$.
In Section~\ref{sec:linear}, we use the cancellation of
$|y|^{-\sigma}-|x|^{-\sigma}$ at $|y|=|x|$ to integrate by parts and obtain
\[
 \norm{\T_\tau G}_\infty\lesssim_a|\tau|^{-3/4}\norm{\nabla G}_{6/5},
 \qquad 0<|\tau|\leq T.
\]

In Section~\ref{sec:proofs}, we test the Duhamel formula for $W^{-1}u$
against $|u|^3u$ in $L^2(\mu)$. Applying the preceding estimate to
$\T_\tau^*=\T_{-\tau}$ and using the spacetime bounds of
Section~\ref{sec:prelim}, we obtain
\[
 \int_0^T\int_{\R^3}W|u|^5\dx\dt\leq C_a(E)\norm{Wf}_1.
\]
The corresponding estimate for the forward group yields the endpoint
decay. For $2<p<\infty$, truncation of $W^{-1}f$ and the $K$-functional
allow us to interpolate between the endpoint bound and the $L^2$
estimate for differences of solutions.
Finally, the lowest spherical harmonic and scaling give the sharp
ranges in Theorem~\ref{thm:powers}.

\section{Linear Estimates and Spacetime Bounds}\label{sec:prelim}

We write $r'$ for the H\"older conjugate of $r$ and
$L^q_{t,x}(I)=L^q(I\times\R^3)$.

Following Kowalski~\cite[Definition~2.1]{Kowalski}, we recall the definition of
Lorentz spaces. For their basic properties and H\"older's inequality, see
Grafakos~\cite[Section~1.4]{Grafakos} and O'Neil~\cite{ONeil}.

\begin{lorentzdef}[Lorentz spaces]\label{def:lorentz}
Let $d\ge1$, $1\le p<\infty$ and $0<q\le\infty$.
The Lorentz space $L^{p,q}(\R^d)$ consists of all measurable
functions $f\colon\R^d\to\C$ with finite quasi-norm
\[
  \|f\|_{L^{p,q}(\R^d)}
  =p^{1/q}\left\|\lambda\,d_f(\lambda)^{1/p}\right\|_{L^q((0,\infty),\,\di\lambda/\lambda)},
\]
where $d_f(\lambda)=|\{x\in\R^d:|f(x)|>\lambda\}|$
and $|\cdot|$ denotes Lebesgue measure.
\end{lorentzdef}

We have $L^{p,p}=L^p$ isometrically and
$L^{p,q_1}\hookrightarrow L^{p,q_2}$ for $0<q_1\le q_2\le\infty$.

By the sharp Hardy inequality~\cite[Section~1.1]{Sobolev},
$\mathcal D(H^{1/2})=H^1(\R^3)$ and, for $g\in H^1(\R^3)$,
\begin{equation}\label{eq:form}
  (1+4a)\|\nabla g\|_2^2\le\|H^{1/2}g\|_2^2
  =\|\nabla g\|_2^2+a\||x|^{-1}g\|_2^2\le\|\nabla g\|_2^2.
\end{equation}
Thus $H^{1/2}$ extends boundedly from $\dot H^1$ to $L^2$.
By spectral calculus and density, for $g\in\dot H^1$,
\[
  U(\cdot)g\in C(\R;\dot H^1),\qquad
  H^{1/2}U(t)g=U(t)H^{1/2}g,\qquad \|H^{1/2}U(t)g\|_2=\|H^{1/2}g\|_2.
\]
For $1<r<3$ and $g\in\dot W^{1,r}(\R^3)$, the Sobolev and Hardy inequalities give
\begin{equation}\label{eq:hardy}
  \|g\|_{3r/(3-r)}\lesssim_r\|\nabla g\|_r,\qquad
  \||x|^{-1}g\|_r\leq\frac{r}{3-r}\|\nabla g\|_r.
\end{equation}
For $2\le r<3/\sigma$ and $t\ne0$, the dispersive estimate of Miao, Su and
Zheng~\cite{MSZ} reads
\begin{equation}\label{eq:disp}
  \|U(t)g\|_r\lesssim_{a,r}|t|^{-3(1/2-1/r)}\|g\|_{r'},\qquad
  g\in L^{r'}(\R^3).
\end{equation}
We call $(q,r)$ \emph{admissible} if $2\le q,r\le\infty$ and $2/q+3/r=3/2$.

We recall the Strichartz estimates for $H$. Estimate~\eqref{eq:lorstr}
follows from~\eqref{eq:homlor}, the dual of the homogeneous Strichartz estimate~\cite{BPST}
and the time restriction lemma~\cite[Proposition~2.1]{AC} (cf.~\cite{CK}).

\begin{lemma}[Strichartz estimates {\cite[Corollary~3.5]{AC}, \cite[Theorem~2.1]{WXZ}}]\label{lem:time}
Let $(q,r)$ and $(\widetilde q,\widetilde r)$ be admissible.
Let $v$ be the mild solution of $(\I\partial_t-H)v=G$ on $I$
with $v(t_0)=g\in L^2$, $t_0\in I$. If $q\ne\widetilde q'$, then
\begin{equation}\label{eq:str}
  \|v\|_{L_t^qL_x^r(I)}\lesssim_{a,q,\widetilde q}
  \|g\|_2+\|G\|_{L_t^{\widetilde q'}L_x^{\widetilde r'}(I)}.
\end{equation}
For $2<s\le q<\infty$, we have
\begin{equation}\label{eq:homlor}
  \|U(t-t_0)g\|_{L_t^{q,s}L_x^r(I)}\lesssim_{a,q,s}\|g\|_2
\end{equation}
and
\begin{equation}\label{eq:lorstr}
  \|v\|_{L_t^{q,s}L_x^r(I)}
  \lesssim_{a,q,\widetilde q,s}\|g\|_2+\|G\|_{L_t^{\widetilde q'}L_x^{\widetilde r'}(I)}.
\end{equation}
In particular, taking $(q,r)=(16,24/11)$, $(\widetilde q,\widetilde r)=(2,6)$
and $s=4$ in~\eqref{eq:lorstr}, we obtain
\[
  \|v\|_{L_t^{16,4}L_x^{24/11}(I)}
  \lesssim_a \|g\|_2+\|G\|_{L_t^2L_x^{6/5}(I)}.
\]
\end{lemma}

\begin{lemma}[Equivalence of Sobolev norms {\cite[Theorem~1.2]{Sobolev}}]\label{lem:sob}
Let $a$ be as in~\eqref{eq:range}. For $g\in\test$,
\begin{equation}\label{eq:comparison}
  \|H^{1/2}g\|_p\simeq_{a,p}\|\nabla g\|_p,\qquad
  \frac{3}{3-\sigma}<p<\frac{3}{1+\sigma}.
\end{equation}
Moreover, the estimate $\|H^{1/2}g\|_p\lesssim_{a,p}\|\nabla g\|_p$ holds
throughout $\frac{3}{3-\sigma}<p<3$.
\end{lemma}

For $p$ as in~\eqref{eq:comparison}, the Riesz transform $\nabla H^{-1/2}$
is bounded on $L^p$~\cite[Corollary~1.7]{HL}. Hence, for $g\in H^1$ with $H^{1/2}g\in L^p$,
\[
  \|\nabla g\|_p=\|\nabla H^{-1/2}H^{1/2}g\|_p
  \lesssim_{a,p}\|H^{1/2}g\|_p.
\]

By density, $H^{1/2}$ extends to a bounded operator from $\dot W^{1,6/5}$ to $L^{6/5}$.
For $g\in L^2\cap\dot W^{1,6/5}$, H\"older's inequality gives
\begin{equation}\label{eq:cutoff}
  R^{-1}\|g\|_{L^{6/5}(A_R)}\lesssim\|g\|_{L^2(A_R)},\qquad
  A_R=\{x\in\R^3:R<|x|<2R\}.
\end{equation}
Thus cutting off near zero and infinity and then mollifying yields
convergence in both $L^2$ and $\dot W^{1,6/5}$.

Set $Z(t)=\norm{\nabla u(t)}_{24/11}$. By Definition~\ref{def:lorentz},
$\norm{Z^4}_{L_t^{4,1}}=\norm{Z}_{L_t^{16,4}}^4$.

\begin{lemma}[Global spacetime bounds]\label{lem:global}
Let $u=S_t f$ with $f\in H^1$ and $\norm{\nabla f}_2\leq E$. Then on $\R$,
\begin{equation}\label{eq:global}
 \norm{u}_{L^{10}_{t,x}}+
 \norm{H^{1/2}u}_{L^\infty_tL^2_x\cap L^{10}_tL^{30/13}_x\cap L^{8/3}_tL^4_x}
 +\norm{Z}_{L^{16,4}_t}\leq C_a(E).
\end{equation}
In particular, $\norm{Z^4}_{L^{4,1}_t}\leq C_a(E)$. For any two such solutions
$u_i=S_t f_i$,
\begin{equation}\label{eq:massdiff}
 \norm{u_1-u_2}_{L^\infty_tL^2_x\cap L^{10/3}_{t,x}}
 \leq C_a(E)\norm{f_1-f_2}_2 .
\end{equation}
\end{lemma}

\begin{proof}
Let $u$ denote either solution and set $z=u_1-u_2$.
By the local and global theory in~\cite{KMVZZ}, energy conservation
and~\eqref{eq:form}, $u\in C(\R;H^1)$, $H^{1/2}u\in L^{10}_{t,\mathrm{loc}}L^{30/13}_x$ and
$\norm{u}_{L^{10}_{t,x}}+\norm{H^{1/2}u}_{L^\infty_tL^2_x}\leq C_a(E)$.

For $T>0$, partition $[-T,T]$ at $0$ into $O_{a,E,\delta}(1)$ intervals $J$ with
$\max_i\norm{u_i}_{L^{10}_{t,x}(J)}\leq\delta$.
Let $t_J$ be the endpoint nearest $0$ and restrict all norms to $J$.
Lemma~\ref{lem:sob}, the chain rule and H\"older's inequality give
\begin{equation}\label{eq:derivforce}
 \norm{H^{1/2}F(u)}_{L^2_tL^{6/5}_x}
 \lesssim_a \norm{|u|^4\nabla u}_{L^2_tL^{6/5}_x}
 \lesssim_a \norm{u}_{L^{10}_{t,x}}^4\norm{H^{1/2}u}_{L^{10}_tL^{30/13}_x}.
\end{equation}
Applying~\eqref{eq:str} and~\eqref{eq:lorstr} to $H^{1/2}u$ with $(\widetilde q,\widetilde r)=(2,6)$
and using~\eqref{eq:derivforce}, we obtain
\[
 \norm{H^{1/2}u}_{L^\infty_tL^2_x\cap L^{10}_tL^{30/13}_x\cap L^{8/3}_tL^4_x
 \cap L^{16,4}_tL^{24/11}_x}
 \lesssim_a \norm{H^{1/2}u(t_J)}_2+\delta^4\norm{H^{1/2}u}_{L^{10}_tL^{30/13}_x}.
\]
Similarly, $|F(u_1)-F(u_2)|\lesssim (|u_1|^4+|u_2|^4)|z|$
and~\eqref{eq:str} with $\widetilde q=\widetilde r=10/3$ give
\[
 \norm{z}_{L^\infty_tL^2_x\cap L^{10/3}_{t,x}}
 \lesssim_a \norm{z(t_J)}_2+\delta^4\norm{z}_{L^{10/3}_{t,x}}.
\]
For sufficiently small $\delta=\delta(a)$, absorb the last term in each estimate.
Iteration from $z(0)=f_1-f_2$ gives~\eqref{eq:massdiff} on $[-T,T]$.
Summing the bounds for $H^{1/2}u$ and using~\eqref{eq:comparison} at $p=24/11$
gives~\eqref{eq:global} on $[-T,T]$.
Letting $T\to\infty$ concludes the proof.
\end{proof}

\begin{remark*}
For $t\in J$, we have
\[
 H^{1/2}\int_{t_J}^t U(t-s)F(u(s))\ds
 =\int_{t_J}^t U(t-s)H^{1/2}F(u(s))\ds.
\]
Since $F(u)\in L^2_{t,x}(J)$, \eqref{eq:cutoff} and Lemma~\ref{lem:sob} yield
$G_n\in C_c^\infty(J^\circ\times(\R^3\setminus\{0\}))$ such that
$G_n\to F(u)$ in $L_t^1L_x^2(J)$ and $H^{1/2}G_n\to H^{1/2}F(u)$ in $L_t^2L_x^{6/5}(J)$.
The identity holds for $G_n$ since $H^{1/2}$ commutes with $U(t)$.
Unitarity and~\eqref{eq:str} at $(\infty,2)$ give convergence of both integrals
in $C(J;L^2)$. The identity follows by closedness of $H^{1/2}$.
\end{remark*}

For $T,\eta>0$, partition $(0,T)$ into intervals $I_1,\ldots,I_N$ such that
\[
 \norm{Z^4}_{L^{4,1}(I_j)}\leq\eta,\qquad
 N\leq 1+\eta^{-4}\norm{Z^4}_{L^{4,1}(0,T)}^4.
\]
Indeed, for $h=Z^4$, Minkowski's integral inequality applied to the
distribution functions gives
$\sum_j\norm{h}_{L^{4,1}(I_j)}^4\leq\norm{h}_{L^{4,1}(0,T)}^4$.
By absolute continuity of the Lorentz norm, we can choose each interval
except possibly the last so that $\norm{h}_{L^{4,1}(I_j)}=\eta$.
Since $|t|^{-3/4}\in L^{4/3,\infty}(\R)$, Lorentz H\"older gives
\begin{equation}\label{eq:kernelLor}
 \sup_{s\in\R}\int_I |t-s|^{-3/4}Z(t)^4\dt\lesssim\norm{Z^4}_{L^{4,1}(I)} .
\end{equation}

\section{Dispersive Estimates for the Conjugated Propagator}\label{sec:linear}

For $\lambda>0$, set
\begin{equation}\label{eq:group}
 W(x)=1+\lambda |x|^{-\sigma},\qquad \di\mu=W^2\dx,\qquad
 \T_\tau G=W^{-1}U(\tau)(WG).
\end{equation}
Multiplication by $W$ is unitary from $L^2(\mu)$ onto $L^2(\dx)$.
Thus $(\T_\tau)_{\tau\in\R}$ is a unitary group on $L^2(\mu)$ with
$\T_\tau^*=\T_{-\tau}$.

\begin{lemma}[Dispersive estimates for $\T_\tau$]\label{lem:group}
Let $0<|\tau|\leq T$, $\lambda\geq T^{\sigma/2}$ and $G\in L^2(\mu)$. Then
\begin{gather}
 \norm{\T_\tau G}_\infty\lesssim_a|\tau|^{-3/2}\norm{G}_{L^1(\mu)},\label{eq:T1}\\
 \norm{\T_\tau G}_\infty\lesssim_a|\tau|^{-3/4}\norm{\nabla G}_{6/5}.\label{eq:Tgrad}
\end{gather}
Here~\eqref{eq:T1} holds for $G\in L^1(\mu)$ and~\eqref{eq:Tgrad} for
$\nabla G\in L^{6/5}(\dx)$, with constants independent of $T$ and $\lambda$.
\end{lemma}

Estimate~\eqref{eq:T1} follows from the kernel bound below.
For~\eqref{eq:Tgrad}, we exploit the cancellation of $|y|^{-\sigma}-|x|^{-\sigma}$ at $|y|=|x|$.

\subsection{Kernel representation}
For $x,y\in\R^3\setminus\{0\}$, write $x=r\omega$ and $y=\rho\omega'$, where
\[
 r=|x|,\qquad \rho=|y|,\qquad
 \omega=\frac{x}{|x|},\qquad \omega'=\frac{y}{|y|},\qquad
 \omega,\omega'\in\mathbb S^2 .
\]
Set $z=r\rho/2$ and
$\nu_\ell=\sqrt{(\ell+1/2)^2+a}$. Let $Z_\ell$ denote the reproducing
kernel of the spherical harmonics of degree $\ell$ in $L^2(\mathbb S^2,\di S)$,
so that $Z_0=(4\pi)^{-1}$. By Fanelli, Felli, Fontelos and
Primo~\cite[Theorem~1.3]{FFFP},
\begin{gather}
 U(1)(x,y)=\e^{\I(r^2+\rho^2)/4}K(x,y),\label{eq:unitK}\\
 K(x,y)=\frac{1}{\I\,2^{3/2}}\sum_{\ell=0}^\infty
 \e^{-\I\pi\nu_\ell/2}z^{-1/2}J_{\nu_\ell}(z)
       Z_\ell(\omega,\omega').\label{eq:series}
\end{gather}
By the kernel estimates in~\cite{FFFP}, the series converges locally
uniformly for $x,y\ne0$ and
\begin{equation}\label{eq:K}
 |K(x,y)|\lesssim_a 1+(r\rho)^{-\sigma}.
\end{equation}
Applying Bessel's equation term by term in~\eqref{eq:series},
as in Gao, Zhang and Zheng~\cite{GZZ}, we obtain
\begin{equation}\label{eq:Keigen}
 H_yK(x,y)=\tfrac14r^2 K(x,y).
\end{equation}
Local uniform convergence gives~\eqref{eq:Keigen} in distributions for $y\ne0$,
and elliptic regularity yields the pointwise identity.
Scaling and complex conjugation in~\eqref{eq:unitK} give, for $\tau\ne0$,
\[
 |U(\tau)(x,y)|\lesssim_a
 |\tau|^{-3/2}\bigl(1+|\tau|^\sigma |x|^{-\sigma}|y|^{-\sigma}\bigr).
\]
Since $W^{-1}\leq1$ and $|x|^{-\sigma}/W\leq\lambda^{-1}$, integration against $g$ yields
\begin{equation}\label{eq:separate}
 \norm{W^{-1}U(\tau)g}_\infty\lesssim_a |\tau|^{-3/2}
 \left(\norm{g}_1+\frac{|\tau|^\sigma}{\lambda}\norm{|x|^{-\sigma}g}_1\right)
\end{equation}
first for $g\in\test$ and then by density for $g\in L^2$ with $g,|x|^{-\sigma}g\in L^1$.
Taking $g=WG$ and using $|\tau|^\sigma\leq\lambda^2$ proves~\eqref{eq:T1}, since
$\norm{WG}_1+\lambda\norm{|x|^{-\sigma}WG}_1=\norm{G}_{L^1(\mu)}$.

\subsection{A pointwise bound from the heat kernel}

For the weighted Sobolev estimate below, we adapt the heat semigroup
arguments of Coulhon~\cite[proof of Theorem~1, p.~346]{Coulhon} and
Ozawa and Takeuchi~\cite[proof of Theorem~1.1(i), p.~374]{OT}.

\begin{lemma}\label{lem:heat}
Let $3<p\leq\infty$. If $z\in\mathcal D(H^{1/2})$ and $H^{1/2}z\in L^p$, then
\begin{equation}\label{eq:heatemb}
 |z(x)|\lesssim_{a,p}(1+|x|^{-\sigma})
 \bigl(\norm{z}_2+\norm{H^{1/2}z}_p\bigr)
\end{equation}
for almost every $x$. Consequently, for $G\in L^2$ with
$\nabla G\in L^{6/5}$,
\begin{equation}\label{eq:basic}
 |U(\tau)G(x)|\lesssim_a |\tau|^{-3/4}(1+|\tau|^{\sigma/2}|x|^{-\sigma})\norm{\nabla G}_{6/5},\qquad \tau\ne0.
\end{equation}
\end{lemma}

\begin{proof}
The heat kernel estimates of Liskevich and Sobol~\cite{LS} and Milman
and Semenov~\cite{MS}, as stated in~\cite[Theorem~2.1]{Sobolev}, give
\[
 |\e^{-sH}(x,y)|\lesssim_a s^{-3/2}\e^{-c|x-y|^2/s}
 \left(1+\frac{\sqrt{s}}{|x|}\right)^\sigma
 \left(1+\frac{\sqrt{s}}{|y|}\right)^\sigma,\qquad s>0.
\]
For $q\in\{2,p\}$ we have $1\leq q'\leq2$ and $\sigma q'<3$. Hence
\[
 \sup_{b\in\R^3}\int_{\R^3}\e^{-cq'|b-\eta|^2}
 (1+|\eta|^{-1})^{\sigma q'}\,\di\eta
 \lesssim_a 1+\int_0^1\rho^{2-\sigma q'}\,\di\rho\lesssim_a 1.
\]
For $f\in L^2\cap L^q$, taking $b=x/\sqrt{s}$ and $y=\sqrt{s}\,\eta$ gives
\[
 |\e^{-sH}f(x)|\leq\norm{\e^{-sH}(x,\cdot)}_{q'}\norm{f}_q
 \lesssim_a s^{-3/(2q)}(1+s^{\sigma/2}|x|^{-\sigma})\norm{f}_q .
\]
By the heat semigroup Littlewood--Paley decomposition of
Killip et al.~\cite[Section~5]{Sobolev} at $N=1$ and the case $q=2$,
\[
 z=\e^{-H}z+(I-\e^{-H})z,\qquad
 |\e^{-H}z(x)|\lesssim_a(1+|x|^{-\sigma})\norm{z}_2.
\]
Following Coulhon and Duong~\cite[p.~1160]{CD}, we write in $L^2$
\begin{equation}\label{eq:laplace}
 (I-\e^{-H})z=\frac1{\sqrt\pi}\int_0^\infty
 \underbrace{\bigl(s^{-1/2}-\mathbf 1_{\{s>1\}}(s-1)^{-1/2}\bigr)}_{m(s)}
 \e^{-sH}H^{1/2}z\ds .
\end{equation}
Indeed, for $\xi>0$,
\[
 \int_0^\infty m(s)\e^{-s\xi}\ds
 =(1-\e^{-\xi})\int_0^\infty s^{-1/2}\e^{-s\xi}\ds
 =\sqrt\pi\,\frac{1-\e^{-\xi}}{\sqrt\xi}.
\]
Both sides vanish at $\xi=0$ after multiplication by $\sqrt{\xi}$.
Moreover, for $s>1$,
\[
 |m(s)|=\frac{1}{\sqrt{s(s-1)}(\sqrt{s}+\sqrt{s-1})}
 \lesssim
 \begin{cases}
  (s-1)^{-1/2},&1<s<2,\\
  s^{-3/2},&s\geq2 .
 \end{cases}
\]
Thus $m\in L^1(0,\infty)$, and the spectral theorem gives~\eqref{eq:laplace}
with convergence in $L^2$. Taking $q=p$ in the heat estimate gives
\begin{align*}
 \int_0^\infty |m(s)|\,|(\e^{-sH}H^{1/2}z)(x)|\ds
 &\lesssim_a (1+|x|^{-\sigma})\norm{H^{1/2}z}_p
 \int_0^\infty |m(s)|s^{-3/(2p)}(1+s^{\sigma/2})\ds\\
 &\lesssim_{a,p}(1+|x|^{-\sigma})\norm{H^{1/2}z}_p,
\end{align*}
since $\tfrac12+\tfrac{3}{2p}<1$ and $\sigma<1$.
The pointwise and $L^2$ limits of the truncated integrals agree almost
everywhere, proving~\eqref{eq:heatemb}.

For $G\in\test$, apply~\eqref{eq:heatemb} to $z=U(1)G$ with $p=6$.
Since $H^{1/2}$ commutes with $U(1)$ and $6<3/\sigma$, unitarity,
\eqref{eq:disp}, \eqref{eq:comparison} and~\eqref{eq:hardy} give
\[
 \norm{U(1)G}_2+\norm{H^{1/2}U(1)G}_6
 \lesssim_a \norm{G}_2+\norm{H^{1/2}G}_{6/5}
 \lesssim_a\norm{\nabla G}_{6/5}.
\]
Complex conjugation gives the same estimate at time $-1$.
For $\tau\ne0$, set $G_\tau(y)=G(\sqrt{|\tau|}\,y)$. By scaling,
\[
 U(\tau)G(x)=(U(\operatorname{sgn}\tau)G_\tau)(x/\sqrt{|\tau|}),\qquad
 \norm{\nabla G_\tau}_{6/5}=|\tau|^{-3/4}\norm{\nabla G}_{6/5}.
\]
This proves~\eqref{eq:basic} for test functions. Approximation as
in~\eqref{eq:cutoff} and $L^2$ unitarity give the general case.
\end{proof}

\begin{remark*}
\setlength{\abovedisplayskip}{3pt plus 1pt minus 1pt}
\setlength{\belowdisplayskip}{3pt plus 1pt minus 1pt}
\setlength{\abovedisplayshortskip}{2pt plus 1pt}
\setlength{\belowdisplayshortskip}{2pt plus 1pt}
Compare~\eqref{eq:heatemb} with the Sobolev--Morrey embedding
\[
 W^{1,p}(\R^3)\hookrightarrow L^\infty(\R^3)
 \quad\text{for }p>3\quad\text{\cite[Theorem~7.17]{GT}}.
\]
Its weighted analogue reads $\norm{z/(1+|x|^{-\sigma})}_\infty\lesssim_{a,p}\norm{z}_2+\norm{H^{1/2}z}_p$.
For $0<s<1$, the heat kernel bound controls the integrand in~\eqref{eq:laplace}
by $C_a(1+|x|^{-\sigma})\norm{H^{1/2}z}_p\,s^{-1/2-3/(2p)}$. This power of $s$ is integrable
at zero precisely when $\tfrac12+\tfrac{3}{2p}<1$, or $p>3$.
At $p=3$ the time integral of this bound diverges logarithmically.

\emph{Sharpness.} Fix $|x_0|=1$ and $0<\varepsilon<1/4$. Let
$f_\varepsilon(y)=|y-x_0|^{-1}$ on the annulus $\varepsilon<|y-x_0|<1/2$
and zero elsewhere. By~\eqref{eq:form}--\eqref{eq:hardy} and duality,
$z_\varepsilon=H^{-1/2}f_\varepsilon\in\mathcal D(H^{1/2})$ with
$\norm{z_\varepsilon}_2\lesssim_a\norm{f_\varepsilon}_{6/5}\lesssim1$.
Moreover, $\norm{H^{1/2}z_\varepsilon}_3=\norm{f_\varepsilon}_3
\simeq(\log(1/\varepsilon))^{1/3}$.
Integrating the kernel bound
$H^{-1/2}(x,y)\gtrsim_a|x-y|^{-2}(1+|x-y|/|x|)^\sigma$
from~\cite[Lemma~2.2]{Sobolev} over the annulus gives
\[
 \frac{z_\varepsilon(x)}{1+|x|^{-\sigma}}
 \gtrsim_a\int_\varepsilon^{1/2}\frac{\di r}{r}
 \simeq\log(1/\varepsilon),
 \qquad |x-x_0|<\varepsilon/2 .
\]
This excludes $p=3$ in~\eqref{eq:heatemb}. As in~\cite[proof of Proposition~3.2]{Sobolev},
we obtain
$z_\varepsilon(x)\gtrsim_a|x|^{-\sigma}$ for \mbox{$0<|x|<1/4$}.
Since $H^{1/2}z_\varepsilon=f_\varepsilon\in L^p$ for every $3<p\leq\infty$,
the weight has optimal order at zero.

\emph{Persistence of the singularity.} Let $\chi\in C_c^\infty(\R^3)$ equal one
near zero. Then $\chi |x|^{-\sigma}\in H^1$ since $\sigma<1/2$. The relation $a=\sigma(\sigma-1)$ gives
$H(|x|^{-\sigma})=0$ away from zero. The flux of $\nabla(|x|^{-\sigma})$
through $|x|=\varepsilon$ is $O(\varepsilon^{1-\sigma})$, so the identity holds
distributionally on $\R^3$. Thus $H(\chi |x|^{-\sigma})=-2\nabla\chi\cdot\nabla(|x|^{-\sigma})-|x|^{-\sigma}\Delta\chi$ is smooth and compactly supported away from zero.
The Friedrichs form characterization~\cite[Section~1.1]{Sobolev} and induction yield
\[
 \chi|x|^{-\sigma}\in\bigcap_{k=1}^\infty\mathcal D(H^k),
 \qquad \chi|x|^{-\sigma}\notin L^\infty(\R^3).
\]
\end{remark*}

\subsection{Dispersive estimates with power weights}

\begin{lemma}\label{lem:commute}
Let $G,|x|^{-\sigma}G\in L^2$ and $\nabla G\in L^{6/5}$. For $\tau\ne0$, set
$c_\tau(x)=\min\{1,(|x|/\sqrt{|\tau|})^\sigma\}$. Then, for almost every $x$,
\begin{gather}
 |x|^\sigma U(\tau)(|x|^{-\sigma}G)=c_\tau U(\tau)G+R_\tau G,\label{eq:commute}\\
 |R_\tau G(x)|\lesssim_a
   \frac{|\tau|^{-3/4}\norm{\nabla G}_{6/5}}{(1+|x|/\sqrt{|\tau|})^{1/2}}.\label{eq:remainder}
\end{gather}
For $|x|\geq\sqrt{|\tau|}$, we have
$R_\tau G=|x|^\sigma[U(\tau),|x|^{-\sigma}]G$,
where $[U(\tau),|x|^{-\sigma}]G=U(\tau)(|x|^{-\sigma}G)-|x|^{-\sigma}U(\tau)G$.
\end{lemma}

\begin{proof}
Fix $\sigma\leq\alpha\leq3/4$. We prove~\eqref{eq:alphaL} and,
for $\alpha=\sigma$, the sharper estimate~\eqref{eq:remainder}.
First let $\tau=1$ and $G\in\test$.

\emph{Case $0<r\leq1$.}
Let $\zeta\in C_c^\infty(\R^3)$ equal one on $\{\rho\leq1\}$ and vanish
on $\{\rho\geq2\}$. Since $\alpha\geq\sigma$ and $\alpha+\sigma<3/2$,
\eqref{eq:K}, Cauchy--Schwarz and~\eqref{eq:hardy} give
\[
 r^\alpha|U(1)(\zeta |y|^{-\alpha}G)(x)|
 \lesssim_a \norm{\rho^{-\alpha-\sigma}}_{L^2(\rho\leq2)}\norm{G}_2
 \lesssim_{a,\alpha}\norm{\nabla G}_{6/5}.
\]
As $r^\alpha(1+r^{-\sigma})\leq2$, \eqref{eq:basic} and~\eqref{eq:hardy} yield
\[
 r^\alpha|U(1)((1-\zeta)|y|^{-\alpha}G)(x)|
 \lesssim_a \norm{\nabla((1-\zeta)|y|^{-\alpha}G)}_{6/5}
 \lesssim_\alpha \norm{\nabla G}_{6/5}+\norm{G/\rho}_{6/5}
 \lesssim\norm{\nabla G}_{6/5}.
\]
For $\alpha=\sigma$, the same bound for $c_1U(1)G$ follows from~\eqref{eq:basic}.
This proves~\eqref{eq:remainder} on $0<r\leq1$.

\emph{Case $r\geq1$.}
Set $\varphi(y)=\rho^2/4$. By~\eqref{eq:unitK},
\[
 \e^{-\I r^2/4}r^\alpha[U(1),|x|^{-\alpha}]G(x)
 =\int_{\R^3}\e^{\I\varphi}K(x,y)\bigl((r/\rho)^\alpha-1\bigr)G(y)\dy .
\]
Choose $\chi\in C^\infty([0,\infty))$ equal to zero on $[0,1]$ and one
on $[2,\infty)$. Write the integral as $I_0+I_1$ using the factors
$1-\chi(r\rho)$ and $\chi(r\rho)$, respectively.
On $r\rho\leq2$, we have $1+(r/\rho)^\alpha\lesssim_\alpha(r/\rho)^\alpha$.
Thus~\eqref{eq:K} and~\eqref{eq:hardy} give
\[
 |I_0|\lesssim_{a,\alpha} r^{\alpha-\sigma}
 \norm{\rho^{-\alpha-\sigma}}_{L^2(\rho\leq2/r)}\norm{G}_2
 \lesssim_{a,\alpha} r^{2\alpha-3/2}\norm{\nabla G}_{6/5}.
\]

For $I_1$, set $L=r+\rho$, $B=1+(r/\rho)^\alpha$ and
\[
 b_r(\rho)=\chi(r\rho)\frac{(r/\rho)^\alpha-1}{r^2-\rho^2}
 =r^{-2}\chi(r\rho)q(\rho/r),\qquad
 q(s)=\frac{s^{-\alpha}-1}{1-s^2}.
\]
The singularity of $q$ at $s=1$ is removable, with $q(1)=\alpha/2$.
Direct differentiation outside $[1/2,2]$ and smoothness on $[1/2,2]$ give
$|q(s)|+s|q'(s)|\lesssim_\alpha(1+s^{-\alpha})(1+s)^{-2}$.
Since $r\rho|\chi'(r\rho)|\lesssim1$, we obtain
\[
 |b_r(\rho)|+\rho|b'_r(\rho)|\lesssim_\alpha B/L^2 .
\]

Set $g=4b_rG$, so that
$I_1=\tfrac14\int_{\R^3}\e^{\I\varphi}(r^2-\rho^2)Kg\dy$.
Since $|\nabla\varphi|^2=\rho^2/4$ and $\Delta\varphi=3/2$,
testing~\eqref{eq:Keigen} against $\e^{\I\varphi}g$ and integrating by parts in $y$ gives
\[
 I_1=\int_{\R^3}\e^{\I\varphi}
 \left[(\nabla K-\I K\nabla\varphi)\cdot\nabla g
       +(a\rho^{-2}-3\I/2)Kg\right]\dy .
\]
For $r\rho\geq1$, set $\mathcal B=B(y,1/(4r))$. Since $r|\eta|\geq3/4$
for $\eta\in\mathcal B$, \eqref{eq:K}--\eqref{eq:Keigen} and the interior
gradient estimate~\cite[Theorem~3.9]{GT} yield
\[
 |\nabla_y K(x,y)|\lesssim
 r\norm{K(x,\cdot)}_{L^\infty(\mathcal B)}
 +r^{-1}\norm{\Delta_y K(x,\cdot)}_{L^\infty(\mathcal B)}
 \lesssim_a r .
\]
Thus $|\nabla K-\I K\nabla\varphi|\lesssim_a r+\rho=L$.
Since $1+\rho^{-2}\lesssim L/\rho$ and the bound for $b_r$ gives
$|\nabla g|\lesssim_\alpha BL^{-2}(|\nabla G|+|G|/\rho)$,
H\"older's inequality and~\eqref{eq:hardy} yield
\[
 |I_1|\lesssim_{a,\alpha}\int_{\rho\geq1/r}
 \frac{B}{L}\left(|\nabla G|+\frac{|G|}{\rho}\right)\dy
 \lesssim_{a,\alpha}
 \left\|\frac BL\right\|_{L^6(\rho\geq1/r)}\norm{\nabla G}_{6/5}.
\]
In polar coordinates, the substitution $s=\rho/r$ gives
\begin{align*}
 \left\|\frac BL\right\|_{L^6(\rho\geq1/r)}
 &\lesssim_\alpha r^{-1/2}
     \left(1+\int_{r^{-2}}^1s^{2-6\alpha}\ds\right)^{1/6}\\
 &\lesssim_\alpha
 \begin{cases}
 r^{-1/2}, & \alpha<1/2,\\
 r^{-1/2}(1+\log r)^{1/6}, & \alpha=1/2,\\
 r^{2\alpha-3/2}, & \alpha>1/2 .
 \end{cases}
\end{align*}
For $\alpha=\sigma<1/2$, we conclude that
$|I_0|+|I_1|\lesssim_a r^{-1/2}\norm{\nabla G}_{6/5}$, proving~\eqref{eq:remainder}.
For $\sigma\leq\alpha\leq3/4$, both terms are uniformly bounded by
$C_{a,\alpha}\norm{\nabla G}_{6/5}$. Together with~\eqref{eq:basic}
and the case $r\leq1$, this proves~\eqref{eq:alphaL} at $\tau=1$.

For $\tau\ne0$, apply the unit time estimates to $G_\tau$ as in
Lemma~\ref{lem:heat} and use complex conjugation for $\tau<0$.
The dilation factors of $|x|^{-\alpha}$ and $|x|^{\alpha}$ cancel, while
$c_1(x/\sqrt{|\tau|})=c_\tau(x)$ and
$\norm{\nabla G_\tau}_{6/5}=|\tau|^{-3/4}\norm{\nabla G}_{6/5}$.

For general $G$, the approximation in~\eqref{eq:cutoff} also converges in
$L^2(|x|^{-2\sigma}\dx)$ by dominated convergence for the cutoffs and local boundedness
of $|x|^{-\sigma}$ away from zero. For fixed $\tau\ne0$, unitarity on $L^2$ and
passage to an almost everywhere convergent subsequence
give~\eqref{eq:commute}--\eqref{eq:remainder}.
\end{proof}

\begin{remark*}
By~\eqref{eq:Keigen} and $\Delta_y\e^{\I\varphi}=(3\I/2-\rho^2/4)\e^{\I\varphi}$,
\[
 \frac{r^2-\rho^2}{4}\e^{\I\varphi}K
 =-\operatorname{div}_y\!\left[\e^{\I\varphi}
   (\nabla_y K-\I K\nabla_y\varphi)\right]
   +\left(a\rho^{-2}-\frac{3\I}{2}\right)\e^{\I\varphi}K .
\]
To integrate by parts in $I_1$, we therefore write
$\chi(r\rho)((r/\rho)^\alpha-1)=(r^2-\rho^2)b_r(\rho)$.
The cancellation at $\rho=r$ makes $b_r$ smooth there.
On $r\rho\geq1$, we have $1+\rho^{-2}\leq L/\rho$, so the zeroth-order
integrand is bounded by $C_{a,\alpha}(B/L)|G|/\rho$.
The estimate follows by H\"older's and Hardy's inequalities.
\end{remark*}

\begin{proof}[Completion of the proof of Lemma~\ref{lem:group}]
For $G\in L^2(\mu)$ with $\nabla G\in L^{6/5}$, we have $G,|x|^{-\sigma}G\in L^2$.
By~\eqref{eq:commute},
\[
 \T_\tau G=\frac{1+\lambda |x|^{-\sigma} c_\tau}{W}U(\tau)G
           +\frac{\lambda |x|^{-\sigma}}{W}R_\tau G .
\]
Since $|\tau|^{\sigma/2}\leq\lambda$, we have
$W^{-1}+c_\tau\lesssim(1+|\tau|^{\sigma/2}|x|^{-\sigma})^{-1}$.
Thus~\eqref{eq:basic} and~\eqref{eq:remainder} imply~\eqref{eq:Tgrad}.
\end{proof}

\section{Proofs of the main results}\label{sec:proofs}

\subsection{Spacetime bounds and endpoint decay}
Fix $T>0$ and let $W,\mu,\T_\tau$ be as in~\eqref{eq:group} with
$\lambda\geq T^{\sigma/2}$. For $f\in\dot H^1\cap L^1$, we have
$f\in H^1$ and $Wf\in L^1$. Since $F(u)\in L^2_{t,x}$ by~\eqref{eq:global},
\eqref{eq:duhamel} gives, in $L^2(\mu)$ for $0\leq t\leq T$,
\begin{equation}\label{eq:cd}
 W^{-1}u(t)=\T_t(W^{-1}f)
 -\I\int_0^t\T_{t-s}\bigl(W^{-1}F(u(s))\bigr)\ds .
\end{equation}

\begin{lemma}\label{lem:source}
For $f\in\dot H^1\cap L^1$ and $\lambda\geq T^{\sigma/2}$,
\[
 \int_0^T\int_{\R^3}W|u|^5\dx\dt\leq C_a(E)\norm{Wf}_1 .
\]
\end{lemma}

\begin{proof}
Set $Q(t)=|u(t)|^3u(t)$ and $g(t)=\int_{\R^3}W|u(t)|^5\dx$.
Since $u\in C([0,T];H^1)$ and $W\in L^6(B_1)$, we have $g\in L^1(0,T)$.
For almost every $t$, $u(t)\in L^8\cap L^{10}$. Since $\sigma<3/10$,
\[
 \norm{WQ(t)}_{L^2(B_1)}\leq\norm{W}_{L^{10}(B_1)}\norm{u(t)}_{10}^4,
 \qquad
 \norm{WQ(t)}_{L^2(B_1^c)}\leq(1+\lambda)\norm{u(t)}_8^4 .
\]
Thus $Q(t)\in L^2(\mu)$. By~\eqref{eq:hardy} and the chain rule,
\begin{equation}\label{eq:Q}
 \norm{\nabla Q(t)}_{6/5}+\norm{\nabla(|u(t)|^4)}_{6/5}
 \lesssim\norm{u(t)}_8^3 Z(t)\lesssim Z(t)^4 .
\end{equation}
Since $\di\mu=W^2\dx$ and $u\overline{Q}=|u|^5$, we have
\[
 \inner{W^{-1}u(t),Q(t)}_{L^2(\mu)}
 =g(t)=\norm{W^{-1}F(u(t))}_{L^1(\mu)},\qquad
 \norm{W^{-1}f}_{L^1(\mu)}=\norm{Wf}_1 .
\]
Testing~\eqref{eq:cd} against $Q(t)$ and using $\T_\tau^*=\T_{-\tau}$, we obtain
\[
 g(t)=\inner{W^{-1}f,\T_{-t}Q(t)}_{L^2(\mu)}
 -\I\int_0^t\inner{W^{-1}F(u(s)),\T_{s-t}Q(t)}_{L^2(\mu)}\ds .
\]
For almost every $t\in(0,T)$, \eqref{eq:Tgrad} and~\eqref{eq:Q} give
\[
 \norm{\T_{s-t}Q(t)}_\infty
 \lesssim_a(t-s)^{-3/4}\norm{\nabla Q(t)}_{6/5}
 \lesssim_a(t-s)^{-3/4}Z(t)^4,\qquad 0\leq s<t .
\]
H\"older's inequality with respect to $\mu$ and the preceding estimate yield
\begin{align*}
 g(t)&\leq\norm{Wf}_1\norm{\T_{-t}Q(t)}_\infty
       +\int_0^t g(s)\norm{\T_{s-t}Q(t)}_\infty\ds\\
 &\lesssim_a Z(t)^4\left(t^{-3/4}\norm{Wf}_1+
          \int_0^t(t-s)^{-3/4}g(s)\ds\right).
\end{align*}
Let $I_j=(t_{j-1},t_j)$ be the intervals in the partition preceding
\eqref{eq:kernelLor} and set $G_j=\int_{I_j}g(t)\dt$.
By~\eqref{eq:kernelLor} with $s=0$,
$\int_{I_j}t^{-3/4}Z(t)^4\dt\lesssim\eta$.
For fixed $0<s<t_j$, the second term involves only $t\in I_j\cap(s,t_j)$.
Hence Tonelli's theorem and the uniform bound~\eqref{eq:kernelLor} yield
\begin{align*}
 \int_{I_j} Z(t)^4\int_0^t (t-s)^{-3/4}g(s)\ds\dt
 &=\int_0^{t_j} g(s)\int_{\max\{s,t_{j-1}\}}^{t_j}
       (t-s)^{-3/4}Z(t)^4\dt\ds\\
 &\lesssim\eta\int_0^{t_j}g(s)\ds
 =\eta\sum_{i\leq j}G_i .
\end{align*}
Integrating the estimate for $g(t)$ over $I_j$ now gives
\[
 G_j\leq C_a\eta\left(\norm{Wf}_1+\sum_{i\leq j}G_i\right).
\]
Choose $C_a\eta\leq1/2$. Absorbing the term with $i=j$ and iterating, we obtain
\[
 \sum_{j=1}^N G_j\leq (1+2C_a\eta)^N\norm{Wf}_1\leq C_a(E)\norm{Wf}_1 ,
\]
since $N\leq C_a(E)$ by~\eqref{eq:global}.
\end{proof}

\begin{proof}[Proof of Theorem~\ref{thm:refined}]
By $S_{-t}f=\overline{S_t\bar f}$, it suffices to consider positive times.
For $A<\infty$, interpolation, \eqref{eq:global} and~\eqref{eq:massdiff} give
\[
 \iint_{\R\times\R^3}|u|^5\dx\dt
 \leq\norm{u}_{L^{10/3}_{t,x}}^{5/2}\norm{u}_{L^{10}_{t,x}}^{5/2}
 \leq C_a(E)\norm{f}_2^{5/2}
 \leq C_a(E)\norm{f}_1\norm{f}_6^{3/2}
 \leq C_a(E)A .
\]
Dividing the estimate of Lemma~\ref{lem:source} by $\lambda$ gives
\[
 \int_0^T\int_{\R^3}|x|^{-\sigma}|u|^5\dx\dt
 \leq C_a(E)(\lambda^{-1}A+B).
\]
Letting $\lambda\to\infty$ and then $T\to\infty$ proves~\eqref{eq:pure}
for these data.

If only $B<\infty$, take $f_R(x)=\zeta(x/R)f(x)$, where
$\zeta\in C_c^\infty(\R^3)$, $0\leq\zeta\leq1$ and $\zeta=1$ on $B_1$.
Then $f_R\in H^1\cap L^1$ and $f_R\to f$ in $\dot H^1$ by~\eqref{eq:hardy},
since $\norm{f\nabla(\zeta(\cdot/R))}_2\lesssim
\norm{|x|^{-1}f}_{L^2(|x|\geq R)}\to0$.
By the stability theorem of Killip et al.~\cite{KMVZZ}, $S_t f_R\to S_t f$ in
$C([0,T];\dot H^1)$ for each $T>0$, hence almost everywhere along a
subsequence by Sobolev embedding. Since $\norm{\nabla f_R}_2\lesssim E$
and $\norm{|x|^{-\sigma}f_R}_1\leq B$, Fatou's lemma gives
\[
 \int_0^T\int_{\R^3}|x|^{-\sigma}|u|^5\dx\dt\leq C_a(E)B.
\]
Letting $T\to\infty$ proves~\eqref{eq:pure}.

We now prove~\eqref{eq:pointwise}. Assume $0<A<\infty$ and set
\[
 M(t)=t^{3/2}\norm{W^{-1}u(t)}_\infty,\qquad 0<t\leq T.
\]
The map $t\mapsto M(t)$ is lower semicontinuous by $L^2$ continuity.
By Lemma~\ref{lem:heat} at $p=4$ and mass conservation,
\[
 M(t)\lesssim_a t^{3/2}\max(1,\lambda^{-1})
 \bigl(\norm{f}_2+\norm{H^{1/2}u(t)}_4\bigr).
\]
Thus $M\in L^{8/3}(0,T)$ by~\eqref{eq:global}.
Since $|\nabla\log W|\leq\sigma/|x|$, the chain rule,
\eqref{eq:hardy} and~\eqref{eq:Q} give, for almost every $s$,
\begin{align*}
 \norm{\nabla(W^{-1}F(u(s)))}_{6/5}
 &\lesssim_a\norm{W^{-1}u(s)}_\infty
 \left(\norm{u(s)}_8^3 Z(s)+\norm{|x|^{-1}|u(s)|^4}_{6/5}\right)\\
 &\lesssim_a\norm{W^{-1}u(s)}_\infty Z(s)^4 .
\end{align*}
The derivative extends across the origin by~\eqref{eq:cutoff}, since
$W^{-1}F(u(s))\in L^2$.

For each $0<t\leq T$ and almost every $s\in(0,t)$, use $t^{3/2}\lesssim(t-s)^{3/2}+s^{3/2}$
and apply~\eqref{eq:separate} and~\eqref{eq:Tgrad}, respectively. This gives
\begin{align*}
 t^{3/2}\norm{\T_{t-s}\bigl(W^{-1}F(u(s))\bigr)}_\infty
 &\lesssim_a \norm{F(u(s))}_1
   +\frac{T^\sigma}{\lambda}\norm{|x|^{-\sigma}F(u(s))}_1\\
 &\quad +(t-s)^{-3/4}Z(s)^4 M(s).
\end{align*}
Applying~\eqref{eq:separate} to the initial term in~\eqref{eq:cd}
and using~\eqref{eq:unw}--\eqref{eq:pure}, we obtain
\begin{equation}\label{eq:volterra2}
 M(t)\leq C_a(E)\left(A+\frac{T^\sigma}{\lambda}B\right)
 +C_a\int_0^t(t-s)^{-3/4}Z(s)^4 M(s)\ds .
\end{equation}
Indeed, $Z^4M\in L^{8/5}(0,T)$ by H\"older's inequality, so the integral
is finite almost everywhere by fractional integration~\cite[Chapter~V]{Stein}.
For each such $t$, pair~\eqref{eq:cd} with $\phi\in L^1(\mu)\cap L^2(\mu)$.
The preceding bounds control $t^{3/2}|\inner{W^{-1}u(t),\phi}_{L^2(\mu)}|$
by the right-hand side of~\eqref{eq:volterra2} times $\norm{\phi}_{L^1(\mu)}$.
The claim follows by duality.

We use the partition preceding~\eqref{eq:kernelLor}
(cf.~\cite[Section~3]{Kowalski}, \cite[Section~4]{WXZ} and~\cite[Section~4]{JL}).
For $I=I_j$ and $t\in I$, set
\[
 \mathcal A_I m(t)=C_a\int_{I\cap(0,t)}(t-s)^{-3/4}Z(s)^4m(s)\ds .
\]
By~\eqref{eq:kernelLor} and fractional integration,
\[
 \norm{\mathcal A_I m}_{L^\infty(I)}
 \lesssim_a\eta\norm{m}_{L^\infty(I)},\qquad
 \norm{\mathcal A_I m}_{L^{8/3}(I)}
 \lesssim_a\norm{Z^4m}_{L^{8/5}(I)}
 \lesssim_a\eta\norm{m}_{L^{8/3}(I)}.
\]
Choose $\eta=\eta(a)$ so that both operator norms are at most $1/2$.
If $M\leq L$ on the preceding intervals, \eqref{eq:kernelLor}
and~\eqref{eq:volterra2} give
\[
 M\leq D_j+\mathcal A_I M\quad\text{on }I,\qquad
 D_j=C_a(E)\left(A+\frac{T^\sigma}{\lambda}B+L\right).
\]
Set $d=(M-2D_j)_+$. Since $\mathcal A_I$ is positive and
$\mathcal A_I(2D_j)\leq D_j$, we have $d\leq\mathcal A_I d$. Thus
\[
 \norm{d}_{L^{8/3}(I)}\leq\tfrac12\norm{d}_{L^{8/3}(I)},
\]
so $M\leq2D_j$ almost everywhere on $I$. Starting with $L=0$ and
iterating over $N\leq C_a(E)$ intervals gives
\[
 \norm{M}_{L^\infty(0,T)}\leq C_a(E)\left(A+\frac{T^\sigma}{\lambda}B\right).
\]
By lower semicontinuity of $M$ on $(0,T]$, the same bound holds at $t=T$. Hence
\begin{equation}\label{eq:Wendpoint}
 \norm{W^{-1}u(T)}_\infty\leq C_a(E)T^{-3/2}
 \left(A+\frac{T^\sigma}{\lambda}B\right),
 \qquad \lambda\geq T^{\sigma/2}.
\end{equation}
Taking $\lambda=T^{\sigma/2}+T^\sigma B/A$ gives~\eqref{eq:pointwise},
since $A+T^\sigma B/\lambda\leq2A$. If $A=0$, then $u=0$.
\end{proof}

\subsection{Finite exponents and fixed weights}
\begin{proof}[Proof of Theorem~\ref{thm:decay}]
For $p=2$, \eqref{eq:scaled} is mass conservation. For $p=\infty$,
taking $\lambda=T^{\sigma/2}$ in~\eqref{eq:Wendpoint} and using time
reversal give
\begin{equation}\label{eq:scaledend}
 \norm{W_t^{-1}S_t f}_\infty\leq C_a(E)|t|^{-3/2}\norm{W_t f}_1 .
\end{equation}
For $2<p<\infty$, we adapt the nonlinear interpolation argument
of Tartar~\cite[proof of Theorem~3, p.~475]{Tartar} and Jiang and Li~\cite{JL}.
Fix $t\ne0$ and set $W=W_t$, $\di\mu=W^2\dx$. Recall that
\[
 K(s,h;X_0,X_1)=\inf_{h=h_0+h_1}
 \bigl(\norm{h_0}_{X_0}+s\norm{h_1}_{X_1}\bigr),\qquad s>0 .
\]
For $m>0$, let $T_m$ be the metric projection of $\C$ onto
$\{|z|\leq m\}$ and set $R_m=I-T_m$. Then
\begin{equation}\label{eq:Ktrunc}
 \inf_{m>0}\bigl(\norm{T_m h}_{L^2(\mu)}+s\norm{R_m h}_{L^1(\mu)}\bigr)
 \leq 2K(s,h;L^2(\mu),L^1(\mu)).
\end{equation}
Indeed, if $h=h_0+h_1$, put $A_0=\norm{h_0}_{L^2(\mu)}$ and
$A_1=\norm{h_1}_{L^1(\mu)}$. Since
$|T_m h|\leq|h_0|+\min(|h_1|,m)$ and
$|R_m h|\leq|h_1|+(|h_0|-m)_+$,
\[
 \norm{T_m h}_{L^2(\mu)}\leq A_0+(mA_1)^{1/2},\qquad
 \norm{R_m h}_{L^1(\mu)}\leq A_1+m^{-1}A_0^2 .
\]
Taking $m=A_0^2/A_1$ and then the infimum over all decompositions
gives~\eqref{eq:Ktrunc}. The cases $A_0A_1=0$ follow by a limit.

Set $f_m=WR_m(W^{-1}f)$. Then $|f_m|\leq|f|$ and
$f\in L^{p'}\cap L^6\subset L^2$. Since $T_m$ is $1$-Lipschitz,
$R_m$ is $2$-Lipschitz. The chain rule along almost every coordinate line~\cite[Section~2.1]{Ziemer}
gives, off the origin,
\[
 |\nabla f_m|\leq2|\nabla f|+3|f||\nabla\log W|
 \leq2|\nabla f|+3\sigma |x|^{-1}|f| .
\]
By~\eqref{eq:hardy}, the $L^2$ error from differentiating a cutoff
near zero is $O(\norm{|x|^{-1}f}_{L^2(A_R)})=o(1)$ as $R\downarrow0$.
Thus $f_m\in H^1$ and $\norm{\nabla f_m}_2\leq(2+6\sigma)E$ uniformly
in $m$ and $t$. Moreover,
\[
 \norm{f-f_m}_2=\norm{T_m(W^{-1}f)}_{L^2(\mu)},\qquad
 \norm{Wf_m}_1=\norm{R_m(W^{-1}f)}_{L^1(\mu)}
 \leq m^{-1}\norm{f}_2^2 .
\]
Decomposing $S_t f=(S_t f-S_t f_m)+S_t f_m$ and applying
\eqref{eq:massdiff} and~\eqref{eq:scaledend}, we obtain
\begin{align*}
 K(s,W^{-1}S_t f;L^2(\mu),L^\infty(\mu))
 &\leq \norm{S_t f-S_t f_m}_2+s\norm{W^{-1}S_t f_m}_\infty\\
 &\leq C_a(E)\bigl(\norm{f-f_m}_2+s|t|^{-3/2}\norm{Wf_m}_1\bigr).
\end{align*}
Taking the infimum over $m>0$ and using~\eqref{eq:Ktrunc} yields
\begin{equation}\label{eq:Kflow}
 K(s,W^{-1}S_t f;L^2(\mu),L^\infty(\mu))
 \leq C_a(E)K(s|t|^{-3/2},W^{-1}f;L^2(\mu),L^1(\mu)).
\end{equation}
For $\theta=1-2/p$, real interpolation~\cite[Chapter~5]{BS} gives
\[
 (L^2(\mu),L^\infty(\mu))_{\theta,p'}=L^{p,p'}(\mu),\qquad
 (L^2(\mu),L^1(\mu))_{\theta,p'}=L^{p'}(\mu).
\]
Multiplying~\eqref{eq:Kflow} by $s^{-\theta}$ and changing variables
$\rho=s|t|^{-3/2}$ in the interpolation norm, we obtain
\begin{align*}
 \norm{W^{-1}S_t f}_{L^{p,p'}(\mu)}
 &\lesssim_{a,p,E}
 \left(\int_0^\infty
 \bigl[s^{-\theta}K(s|t|^{-3/2},W^{-1}f;L^2(\mu),L^1(\mu))\bigr]^{p'}
 \frac{\ds}{s}\right)^{1/p'}\\
 &\leq C_{a,p}(E)|t|^{-3\theta/2}\norm{W^{-1}f}_{L^{p'}(\mu)} .
\end{align*}
Since $p'<p$, $L^{p,p'}(\mu)\hookrightarrow L^p(\mu)$. The identities
\[
 \norm{W^{-1}S_t f}_{L^p(\mu)}=\norm{W^{-\theta}S_t f}_p,\qquad
 \norm{W^{-1}f}_{L^{p'}(\mu)}=\norm{W^\theta f}_{p'}
\]
give~\eqref{eq:scaled}. Finally, $W_t/w\leq\max(1,|t|^{\sigma/2})$ yields
\[
 \norm{w^{-\theta}S_t f}_p
 \leq C_{a,p}(E)|t|^{-3\theta/2}\max(1,|t|^\sigma)^\theta\norm{w^\theta f}_{p'},
\]
which implies~\eqref{eq:fixed}.
\end{proof}

\subsection{Sharpness of the spatial powers}
We first isolate the contribution of the lowest spherical harmonic
(cf.~\cite[Theorems~1.1 and~2.4]{Frequency} and~\cite[Proposition~3.1]{JL}).

\begin{lemma}\label{lem:radial}
Let $\psi\in C_c^\infty(\{1<|y|<2\})$ be radial, nonnegative and
nonzero. If $f(y)=\e^{-\I|y|^2/4}\psi(y)$, then
\[
 \lim_{r\downarrow0}r^\sigma U(1)f(r)
   =c_a\int_{\R^3}|y|^{-\sigma}\psi(y)\dy\ne0 .
\]
\end{lemma}

\begin{proof}
The phase of $f$ cancels the $y$-phase in~\eqref{eq:unitK}, and angular
integration in~\eqref{eq:series} leaves only $\ell=0$. Since
$\nu_0=1/2-\sigma$, the Bessel series~\cite[(10.2.2)]{DLMF} gives
\[
 z^{-1/2}J_{\nu_0}(z)=
 \frac{2^{-\nu_0}}{\Gamma(1+\nu_0)}z^{-\sigma}
 (1+O_a(z^2))\qquad(z\downarrow0).
\]
The expansion is uniform for $1<\rho<2$ as $r\downarrow0$.
The assertion follows with
\[
 c_a=\frac{\e^{-\I\pi\nu_0/2}2^{\sigma-\nu_0}}
 {4\pi\I\,2^{3/2}\Gamma(1+\nu_0)}\ne0 .
 \qedhere
\]
\end{proof}

\begin{proof}[Proof of Theorem~\ref{thm:powers}]
\emph{(i)} For $\alpha\geq\sigma$, we have $w\leq2w_\alpha$,
so~\eqref{eq:alphaN} follows from~\eqref{eq:fixed} at $p=\infty$.
Conversely, suppose~\eqref{eq:alphaN} holds for some $\alpha<\sigma$.
Take $f$ as in Lemma~\ref{lem:radial} and set
$u_\varepsilon(t)=S_t(\varepsilon f)$ for $0<\varepsilon\leq1$.
Energy conservation, \eqref{eq:form} and Sobolev embedding give
$\norm{u_\varepsilon}_{L_t^\infty L_x^6}\lesssim_{a,f}\varepsilon$.
By~\eqref{eq:duhamel} and~\eqref{eq:str},
\[
 \norm{u_\varepsilon-\varepsilon U(t)f}_{L_t^\infty L_x^2(0,1)}
 \lesssim_a\norm{F(u_\varepsilon)}_{L_t^2L_x^{6/5}(0,1)}
 \lesssim_{a,f}\varepsilon^5 .
\]
Hence $\varepsilon^{-1}u_\varepsilon(1)\to U(1)f$ in $L^2$ by continuity.
Applying~\eqref{eq:alphaN} at $t=1$, dividing by $\varepsilon$ and passing
to an almost everywhere convergent subsequence yield
$w_\alpha^{-1}U(1)f\in L^\infty$ by local boundedness of $C_{a,\alpha}$.
This contradicts Lemma~\ref{lem:radial}.

\emph{(ii)} The proof of Lemma~\ref{lem:commute} gives~\eqref{eq:alphaL}
for $\sigma\leq\alpha\leq3/4$. Taking $G(y)=|y|^\alpha f(y)$ in
\eqref{eq:alphaL} rules out $\alpha<\sigma$ by Lemma~\ref{lem:radial}.

For $R\geq1$, let
\[
 G_R(y)=R^{3/2}\e^{-\I|y|^2/4}|Ry|^\alpha\psi(Ry).
\]
Then $G_R\in\test$ and
\[
 \norm{\nabla G_R}_{6/5}\leq
 \norm{\nabla(|y|^\alpha\psi)}_{6/5}
 +\tfrac12 R^{-2}\norm{|y|^{\alpha+1}\psi}_{6/5}.
\]
Since $K(Rx,z/R)=K(x,z)$ by~\eqref{eq:series}, the substitution $z=Ry$
in~\eqref{eq:unitK} gives
\[
 |Rx|^\alpha\bigl|U(1)(|\cdot|^{-\alpha}G_R)(Rx)\bigr|
 =R^{2\alpha-3/2}|x|^\alpha|U(1)f(x)|.
\]
As $U(1)f\ne0$, taking the essential supremum and letting $R\to\infty$
in~\eqref{eq:alphaL} force $2\alpha-3/2\leq0$.
\end{proof}

\raggedbottom

\end{document}